\documentclass[12pt,a4paper]{amsart}

\usepackage[english]{babel}
\usepackage[T1]{fontenc}
\usepackage[utf8]{inputenc}

\usepackage{amsmath}
\usepackage{amssymb}
\usepackage{amsthm}
\usepackage{mathtools}

\usepackage{mathrsfs}

\usepackage{graphicx}
\usepackage{cite}
\usepackage{hyperref}

\usepackage{indentfirst}

\usepackage{ot1patch}

\newtheorem{theorem}{Theorem}[section]
\newtheorem{lemma}[theorem]{Lemma}
\newtheorem{proposition}[theorem]{Proposition}
\newtheorem{corollary}[theorem]{Corollary}
\newtheorem{remark}[theorem]{Remark}

\theoremstyle{definition}
\newtheorem{definition}[theorem]{Definition}
\newtheorem{example}[theorem]{Example}

\newcommand{\R}{\mathbb{R}}

\newcommand{\norm}[1]{\left\lVert #1 \right\rVert}

\begin{document}

\title{On subanalytic functions arc-continuous at a point}

\author{Ramzen Dzhafarov}
\address{Jagiellonian University, Faculty of Mathematics and Computer Science, Institute of Mathematics, Doctoral School of Exact and Natural Sciences, \L ojasiewicza 6, 30-348 Krak\'ow, Poland, ORCID 0009-0002-7224-0997} 
\email{%
\begin{tabular}[t]{@{}l@{}}
ramzen.dzhafarov@doctoral.uj.edu.pl,\\
ramzen.dzhafarov@gmail.com
\end{tabular}%
}
\date{}

\begin{abstract}
S.~\L{}ojasiewicz and M.-A.~Zurro proved that a bounded subanalytic
map has a limit at a point if it has the same limit along every real
analytic arc through that point. We show that arc-continuity alone implies local
boundedness. Thus a subanalytic map is continuous at a point if and only
if it is arc-continuous there. The function proposed as a counterexample in their
paper fails to be arc-continuous at the origin. Using a flat function, we show that arc-continuity need not imply
local boundedness in o-minimal structures on the real field that define
the exponential function.
\end{abstract}

\maketitle

\relpenalty=10000
\binoppenalty=10000
\setlength{\emergencystretch}{1.5em}

\section{Introduction}

In their paper \emph{On the Gradient Inequality}~\cite{LZ},
S.~\L{}ojasiewicz and M.-A.~Zurro related the limit of a bounded
subanalytic map at a point to its limits along real analytic arcs
through that point. Their proof
adapts an argument of K.~Kurdyka and A.~Parusi\'nski \cite{KP}.

Let \(M\) and \(N\) be real analytic manifolds. Recall that a map
\(f\colon M\to N\) is \emph{subanalytic} if its graph \(\Gamma_f\) is
subanalytic in \(M\times N\). A subset of \(M\) is subanalytic if,
locally in \(M\), it agrees with the projection of a relatively compact
semianalytic subset of \(M\times\R^k\) for some \(k\). Here semianalytic
sets are given locally by finite Boolean combinations of real analytic
equalities and inequalities. We refer to \cite{DD,DS} for these notions
and for the Curve Selection Lemma.

\begin{definition}
A map \(f\colon M\to N\) is \emph{arc-continuous at \(a\in M\)} if,
for every germ of a real analytic arc
\(\gamma\colon(\R,0)\to(M,a)\), the composition \(f\circ\gamma\)
is continuous at \(0\).
\end{definition}

Equivalently, \(f(\gamma(t))\to f(a)\) as \(t\to0^+\) for every
such \(\gamma\), since \(t\mapsto\gamma(-t)\) is again an analytic
arc through \(a\).

We recall the following result.

\begin{proposition}[{\cite[Proposition~2.2]{LZ}}]
\label{prop:lz}
Let \(f\colon M\to N\) be a subanalytic map between two real
analytic manifolds and let \(a\in M\). Suppose that \(f\) is bounded
and that, for some \(b\in N\), on each analytic curve germ
\(\mathord{\gamma\colon(\R,0)\to(M,a)}\) one has \((f\circ\gamma)(t)\to b\)
as \(t\to0\). Then \(\displaystyle\lim_{x\to a}f(x)=b\).
\end{proposition}

For maps into a real analytic manifold, we use \emph{bounded} to mean
that the image is contained in a compact subset of the target.
For \(N=\R^n\), this is the usual notion of boundedness.
We say that \(f\) is \emph{locally bounded at \(a\)} if it is bounded
in some neighbourhood of \(a\). In Theorem~\ref{thm:bounded} we prove that every
subanalytic map which is arc-continuous at \(a\) is locally bounded
there. Proposition~\ref{prop:lz} then applies on \(U\) with
\(b=f(a)\), giving continuity at \(a\) (Corollary~\ref{cor:criterion}).
In Example~\ref{ex:lz} we show that the function given after
\cite[Proposition~2.2]{LZ} fails to be arc-continuous at the origin.

Outside the subanalytic category, E.~Bierstone, P.~D.~Milman and
A.~Parusi\'nski \cite{BMP} constructed a discontinuous \emph{arc-analytic}
function, that is, one whose restriction to every real analytic arc is analytic.
Our last example shows why the assumption of subanalyticity is needed in
Theorem~\ref{thm:bounded}.

\section{Main result}

\begin{proof}[Outline of the proof of Proposition~\ref{prop:lz}]
It suffices to take \(N=\R\) and, locally at \(a\), \(M=\R^m\)
with \(m\geq1\). Choose coordinates so that \(a=0\) and \(b=0\).
The function \(f\) is bounded. For sufficiently small \(r>0\), put
\[
  \Gamma(r)=\sup_{\norm{x}=r}|f(x)|.
\]
Boundedness makes \(\Gamma\) subanalytic near zero. Consequently,
for \(\varepsilon>0\) small, the set
\[
 E=\{x\in\R^m:0<\norm{x}<\varepsilon,\quad
              |f(x)|>\Gamma(\norm{x})-\norm{x}\}
\]
is subanalytic. The definition of \(\Gamma\) shows that \(E\) meets every
sphere of radius \(0<r<\varepsilon\), so
\(\mathord{0\in\overline{E\setminus\{0\}}}\). The Curve Selection Lemma gives a real analytic arc \(\gamma\) through \(0\) with
\(\gamma(t)\in E\) for all sufficiently small \(t>0\).
By continuity, \(\norm{\gamma(t)}\) takes all sufficiently small positive
values on every interval \(0<t<\delta\) with \(\delta>0\) small.
Since \(|f(x)|\leq\Gamma(\norm{x})\) for \(x\ne0\), it suffices
to show that \(\Gamma(r)\to0\) as \(r\to0^+\). Along the arc we have
\(0\leq\Gamma(\norm{\gamma(t)})<|f(\gamma(t))|+\norm{\gamma(t)}\).
The right-hand side tends to zero, so
\[
  \lim_{t\to0^+}\Gamma\left(\norm{\gamma(t)}\right)=0. \qedhere
\]
\end{proof}

To pass from non-negative functions to arbitrary real-valued functions
in the proof of Theorem~\ref{thm:bounded}, we use the following fact
(see \cite[Lemma~2.6 and Remark~2.7]{Fernando}).

\begin{lemma}\label{lem:projection}
Let \(M,N,S\) be real analytic manifolds, let \(A\subset M\) be
subanalytic, and let \(f\colon A\to N\) have subanalytic graph in
\(M\times N\). If \(g\colon N\to S\) is a proper subanalytic map,
then \(g\circ f\) is subanalytic.
\end{lemma}

\begin{proof}
Take relatively compact coordinate balls \(U\subset M\) and
\(V\subset S\) whose closures lie in their respective charts. The set

\[
  Z=\{(x,y,z)\in U\times N\times V:
                  (x,y)\in\Gamma_f,\ (y,z)\in\Gamma_g\}
\]
is subanalytic. It is contained in
\(\overline U\times g^{-1}(\overline V)\times\overline V\),
which is compact because \(g\) is proper. Thus \(Z\) is relatively
compact and its projection onto \(M\times S\) is subanalytic. This
projection is precisely \(\Gamma_{g\circ f}\cap(U\times V)\).
\end{proof}

We now prove the main result of this note.

\begin{theorem}\label{thm:bounded}
Let \(f\colon M\to N\) be a subanalytic map between real analytic
manifolds. If \(f\) is arc-continuous at \(a\in M\), then \(f\) is
locally bounded at \(a\).
\end{theorem}

\begin{proof}
Without loss of generality, we may take \(M=\R^m\) locally at
\(a=0\) and \(N=\R\).
We first assume that \(f\geq0\) and \(f(0)=0\). Fix an open ball \(B\)
about \(0\) whose closure lies in the domain of \(f\).
Suppose that \(f\) is unbounded in every neighbourhood of \(0\).
Then there is a sequence \(x_j\in B\) such that \(x_j\to0\) and
\(f(x_j)\to+\infty\). Put
\[
  E=\{x\in B:f(x)>1\}.
\]
For all sufficiently large \(j\) we have \(x_j\in E\), so
\(0\in\overline E\). Also, \(0\notin E\) since \(f(0)=0\).

To show that \(E\) is subanalytic, consider its complement in \(B\).
Let \(\Gamma_f\) be the graph of \(f\) and put
\[
  A=\Gamma_f\cap\left(B\times[0,1]\right).
\]
Since \(f\geq0\), a point \(x\in B\) satisfies \(f(x)\leq1\) precisely
when \((x,f(x))\in A\). Thus, for the projection \(\pi(x,y)=x\), we have
\[
  \pi(A)=\{x\in B:f(x)\leq1\}.
\]
The set \(A\) is subanalytic as the intersection of \(\Gamma_f\) with
the semianalytic set \(B\times[0,1]\). Its closure is contained in
the compact set \(\overline B\times[0,1]\), so \(A\) is relatively
compact. Its projection \(\pi(A)\) is therefore subanalytic, and
so is \(E=B\setminus\pi(A)\) by the complement theorem.

The Curve Selection Lemma gives a real analytic arc \(\gamma\colon(\R,0)\to(\R^m,0)\) with
\(\gamma(t)\in E\) for all sufficiently small \(t>0\). Along this
half of the arc we have \(f(\gamma(t))>1\), whereas arc-continuity
at \(0\) gives \(f(\gamma(t))\to0\). This proves local boundedness
in the non-negative case.

Now let \(f\) have arbitrary sign and put \(b=f(0)\).
The map \(g\colon\R\to\R\) given by \(g(y)=|y-b|\) is proper and
semianalytic. Lemma~\ref{lem:projection} shows that
\(h=g\circ f=|f-b|\) is subanalytic. It is non-negative, vanishes
at \(0\), and tends to \(0\) along every real analytic arc through
\(0\). By the first part of the proof, \(h\) is bounded near \(0\).
The inequality \(|f(x)|\leq |b|+h(x)\) gives the required bound
for \(f\).
\end{proof}

\begin{corollary}\label{cor:criterion}
A subanalytic map \(f\colon M\to N\) is continuous at \(a\in M\)
if and only if it is arc-continuous at \(a\).
\end{corollary}

\begin{proof}
If \(f\) is continuous at \(a\), then \(f\circ\gamma\) is continuous
at \(0\) for every analytic arc \(\gamma\) through \(a\).
Conversely, if \(f\) is arc-continuous at \(a\), Theorem~\ref{thm:bounded}
gives an open neighbourhood \(U\) of \(a\) on which \(f\) is bounded. Along every real analytic arc through \(a\) the limit
is \(f(a)\). Applying Proposition~\ref{prop:lz} to the restriction
of \(f\) to \(U\), with \(b=f(a)\), gives \(f(x)\to f(a)\) as \(x\to a\).
\end{proof}

We return to the function proposed to justify the boundedness assumption
in Proposition~\ref{prop:lz} and show where its arc-continuity fails.

\begin{example}\label{ex:lz}
(See~\cite{LZ}) For each integer \(n\geq1\), put
\[
  A_n=\{(x,y)\in\R^2:0<x<1/n,\quad 0<y<x^n\},
  \qquad f=\sum_{n=1}^{\infty}\mathbf{1}_{A_n},
\]
where \(\mathbf{1}_{A_n}\) denotes the characteristic function of \(A_n\).
The sets \(A_n\) are nested, and each point belongs to only finitely
many of them. The graph of \(f\) consists of
\((\R^2\setminus A_1)\times\{0\}\) and the sets
\((A_n\setminus A_{n+1})\times\{n\}\), \(n\geq1\). This union
is locally finite in \(\R^2\times\R\), so \(f\) is subanalytic.

Consider the analytic arc \(\gamma_n(t)=(t,t^n)\), with \(n\geq2\).
For \(0<t<1/n\), its point \(\gamma_n(t)\) belongs to \(A_j\)
exactly when \(1\leq j<n\). Thus
\[
  f(\gamma_n(t))=n-1,\qquad f(0,0)=0.
\]
These values show that \(f\) is unbounded in every neighbourhood of
the origin. In particular, \(f(\gamma_2(t))=1\) for \(0<t<1/2\), so
\(f\) is not arc-continuous at the origin.
\end{example}

\begin{remark}\label{rem:miller}
The conclusion of Theorem~\ref{thm:bounded} fails for definable functions
in every non-polynomially bounded o-minimal structure expanding the
ordered real field.
Indeed, C.~Miller's dichotomy \cite{Miller} implies that each such
structure defines the exponential function and hence the function \(f\)
of Example~\ref{ex:flat}. This function is unbounded near the origin.
For every arc \(\gamma\) that is real analytic near \(t=0\) and
satisfies \(\gamma(0)=(0,0)\), the composition \(f\circ\gamma\)
is continuous at \(0\).
\end{remark}

\begin{example}\label{ex:flat}
Define \(f\colon\R^2\to\R\) by
\[
  f(x,y)=
  \begin{cases}
    1/x, & x>0\ \text{and}\ 0<y<e^{-1/x^2},\\
    0,   & \text{otherwise}.
  \end{cases}
\]
To see that \(f\) is unbounded near the origin, take
\(z_n=(1/n,\tfrac12e^{-n^2})\). Then \(z_n\to(0,0)\) and
\(f(z_n)=n\).

Let \(\gamma(t)=(x(t),y(t))\) be a real analytic arc through the
origin. We show that \(f(\gamma(t))=0\) for all sufficiently small
\(t>0\). If either coordinate vanishes identically or is negative
for small \(t>0\), the assertion follows from the definition.
Otherwise both coordinates are positive for small \(t>0\), and their
first nonzero Taylor terms give integers \(p,q\geq1\) and constants
\(C,c>0\) such that
\[
  0<x(t)\leq Ct^p,\qquad y(t)\geq ct^q.
\]
Since \(e^{-1/(C^2t^{2p})}=o(t^q)\), it follows that
\(e^{-1/x(t)^2}<y(t)\) for small \(t>0\). This proves the assertion.
Applying it to \(\gamma(-t)\) gives the other half of the arc.
Thus \(f\) is arc-continuous at the origin. Since it is unbounded
in every neighbourhood of the origin, Theorem~\ref{thm:bounded}
implies that \(f\) is not subanalytic on any such neighbourhood.
\end{example}

\section{Acknowledgements}
The author would like to thank M.~Denkowski who first spotted the flaw
in \cite{LZ} and suggested the problem.
During the preparation of this manuscript, the author used ChatGPT (OpenAI) for language editing and formatting. The author reviewed and edited the final text and takes full responsibility for the content of the publication.


\end{document}